\documentclass[11pt, leqno]{amsart}
\usepackage{anyfontsize}
\usepackage{amsmath}
\usepackage{amsthm}
\usepackage{newtxtext, newtxmath}
\usepackage{mathrsfs}

\usepackage{tikz-cd}
\usepackage[parfill]{parskip}

\usepackage{mathtools}
\usepackage[utf8]{inputenc}
\usepackage[T1]{fontenc}

\usepackage{csquotes}

\usepackage{scalerel}[2014/03/10]
\usepackage[usestackEOL]{stackengine}

\usepackage[backref=page]{hyperref}
\hypersetup{
plainpages=false,
colorlinks,
linkcolor={cyan!80!black},
citecolor={magenta!80!black},
urlcolor={magenta!80!black},
bookmarksdepth=2} 
\usepackage[noadjust]{cite}

\newtheorem{thm}{Theorem}[section]

\newtheorem{lem}[thm]{Lemma}
\newtheorem*{pb}{Problem}

\theoremstyle{definition}

\theoremstyle{remark}

\newcommand{\N}{\mathbb{N}}
\newcommand{\C}{\mathbb{C}}
\newcommand{\R}{\mathbb{R}}
\newcommand{\zero}{\mathbf{0}}

\newcommand{\bbS}{\mathbb{S}}

\newcommand{\norm}[1]{\Vert #1 \Vert}
\newcommand{\abs}[1]{\vert #1 \vert}
\newcommand{\ii}{\mathrm{i}}
\newcommand{\G}{\mathrm{G}}
\newcommand{\FL}{\mathrm{FL}}
\renewcommand{\L}{\mathrm{L}}
\renewcommand{\c}{\mathrm{c}}
\newcommand{\bb}{\mathbf{b}}
\newcommand{\ba}{\mathbf{a}}
\newcommand{\be}{\mathbf{e}}
\renewcommand{\H}{\mathrm{H}}
\newcommand{\Gbar}[1]{\overline{#1}{}^\G}
\newcommand{\ceil}[1]{\lceil #1 \rceil}

\DeclareMathOperator{\re}{\mathrm{Re}}

\numberwithin{equation}{section}

\author{Moritz Egert}
\address{Department of Mathematics, Technical University of Darmstadt, Schlossgartenstr.\ 7, 64289 Darmstadt, Germany}
\email{\href{mailto:egert@mathematik.tu-darmstadt.de}{egert@mathematik.tu-darmstadt.de}}

\author{Benjamin W. Kosmala}
\address{Department of Mathematics, Technical University of Darmstadt, Schlossgartenstr.\ 7, 64289 Darmstadt, Germany}
\email{\href{mailto:kosmala@mathematik.tu-darmstadt.de}{kosmala@mathematik.tu-darmstadt.de}}

\author{Sven T. Lauterbach}
\address{Department of Mathematics, Technical University of Darmstadt, Schlossgartenstr.\ 7, 64289 Darmstadt, Germany}
\email{\href{mailto:lauterbach@mathematik.tu-darmstadt.de}{lauterbach@mathematik.tu-darmstadt.de}}

\date{\today}
\title[The upper complex method is not the Gagliardo closure of the lower one]{The upper complex method of interpolation is not the Gagliardo closure of the lower one}

\begin{document}
\begin{abstract}
    We construct a regular Banach couple $(A_0,A_1)$ for which the lower complex interpolation spaces are not Gagliardo closed, even though $A_0$ has the Radon--Nikodym property. This settles an open question in interpolation theory asked by Lozanovski\u{\i} in 1976: In general, the upper complex method does not agree with the Gagliardo closure of the lower one.
\end{abstract}

\maketitle


\section{Introduction}
\label{sec: intro}

Let $(A_0, A_1)$ be a Banach couple, that is, a pair of Banach spaces continuously embedded in a common Hausdorff topological vector space. In his seminal paper \cite{Calderon}, Calder\'on introduced two methods of using holomorphic functions on a strip to construct intermediate spaces between $A_0 \cap A_1$ and $A_0 + A_1$. The lower complex interpolation method, which yields $[A_0, A_1]_\theta$, is a generalization of Thorin's proof of the Riesz--Thorin interpolation theorem and is what the term \enquote{complex interpolation} typically refers to today. The lesser known upper method, which yields $[A_0, A_1]^\theta$, arises naturally when studying the effect of duality on complex interpolation~\cite[\S12.1]{Calderon}. In general, it yields a larger space in the sense that
\begin{align*}
    [A_0, A_1]_\theta \subseteq [A_0, A_1]^\theta, \quad 0 < \theta < 1,
\end{align*}
with continuous inclusion (see, e.g.,~\cite[\S8]{Calderon}; in fact, the inclusion map is an isometry \cite{Bergh}). In many cases, both methods agree; a general criterion for this to happen is Peetre's theorem from~\cite[\S6]{Peetre} (see also \cite[Thm.~8.34]{Pisier}) that lower and upper complex interpolation spaces are the same if $A_0$ has the Radon--Nikodym property (see Section~\ref{sec: prelim} below). In an attempt to understand the gap between the two spaces in the embedding above, Lozanovski\u{\i} in 1976 (see~\cite{Lozanovskii}) posed the following question:

\begin{pb}
    Is it true that for any Banach couple the upper complex interpolation space is the Gagliardo closure of the lower one?
\end{pb}

Here, the Gagliardo closure $\Gbar{A}$ of a normed space $A \subseteq A_0 + A_1$ is the set of all elements that can be reached as the limit in $A_0+A_1$ of a bounded sequence in $A$. This notion goes back to E.~Gagliardo, see for instance~\cite[\S10]{AronszajnGagliardo} for background.  We call $A$ \emph{Gagliardo closed} if $A = \Gbar{A}$.

In fact, the original question of Lozanovski\u{\i} was for a stronger property, namely whether the closure of the unit ball of $[A_0,A_1]_\theta$ within $A_0+A_1$ is exactly the same as the unit ball of $[A_0,A_1]^\theta$. The above question was asked independently later on by Cwikel and Rochberg~\cite[Rem.~2.3]{CwikelRochberg} and Mayoral~\cite[p.~18]{Mayoral}. Taking into account Nilsson's theorem that the Gagliardo closure of the lower complex method agrees with the maximal (or co-orbit) complex functor $\H(\FL^\infty(2^{-n \theta}),\FL^\infty(2^{n(1-\theta)});\FL^\infty)$, see~\cite[\S4]{Nilsson} (or~\cite[\S6.2]{Lauter-Lauter-Lauter-Lauterbach}), the problem above is also equivalent to the question posed by Janson~\cite[\S7]{Janson} whether the upper and the maximal complex method are the same (see also~\cite[\S9]{Ovchinnikov}). The purpose of our note is to answer each of the above questions in the negative by proving the following:

\begin{thm}\label{thm: main}
    There is a (regular) Banach couple $(A_0,A_1)$ such that $A_0$ has the Radon--Nikodym property and $[A_0,A_1]_\theta$ is not Gagliardo closed for any $\theta\in(0,1)$.
\end{thm}

Indeed, for the Banach couple from our theorem, we have
\begin{align*}
    [A_0, A_1]^\theta =  [A_0, A_1]_\theta \subsetneq \Gbar{[A_0, A_1]}_\theta,
\end{align*}
where the first equality is due to the Radon--Nikodym property. The idea to answer Lozanovski\u{\i}'s question in a setting where both complex methods agree is probably our main conceptual achievement.

The construction of $A_0$ and $A_1$ is surprisingly simple. Our couple is also regular (see Section~\ref{sec: prelim} below) without resorting to an abstract regularization argument. For convenience, we retrace the reasoning that led us to discover this counterexample in Section~\ref{sec: strat}. The proof of the theorem is then given in Section~\ref{sec: proof}.

\textbf{Acknowledgment.} This note is an outgrowth of the third named author's master's thesis on Wolff-reiteration and extremal interpolation functors~\cite{Lauter-Lauter-Lauter-Lauterbach}. Work on this thesis began in October 2025 and many further results orbiting around the topic of this note can be found there. All three authors are grateful to Per Nilsson, who supported the thesis by openly sharing his knowledge of lesser-known topics in interpolation theory and beyond. This note also benefited from his insights.

\textbf{AI disclosure.} No generative AI was used in the preparation of this note.


\section{Preliminaries}
\label{sec: prelim}

For general background on interpolation theory we refer, e.g., to the textbook~\cite{Triebel}. Given a Banach couple $(A_0,A_1)$, we consider the Banach spaces $A_0\cap A_1$ and $A_0+A_1$, equipped with the usual norms. The couple is called \emph{regular} if $A_0 \cap A_1$ is dense in both $A_0$ and $A_1$. The space of \emph{admissible functions}, denoted by $\mathcal{F}(A_0,A_1)$ or simply $\mathcal{F}$, contains all bounded and analytic functions $F: \bbS \to A_0+A_1$ on the strip $\bbS\coloneqq\{ z\in\C:0<\re(z)<1\}$, which can be continuously extended to $\overline{\bbS}$ in such a way that for $j=0,1$ the traces $t \mapsto F(j+\ii t)$ are continuous and bounded functions into $A_j$.
This space is endowed with the norm
\begin{align*}
	\norm{F}_{\mathcal{F}} \coloneqq \max\big\{ \sup \nolimits_{t \in \R} \norm{F(\ii t)}_{A_0},\ \sup \nolimits_{t \in \R} \norm{F(1 +\ii t)}_{A_1}\big\}.
\end{align*}
For $\theta\in(0,1)$, the \emph{(lower) complex interpolation space} is $[A_0,A_1]_\theta \coloneqq \{F(\theta)\,|\, F \in \mathcal{F}\}$, equipped with the quotient norm $\norm{f}_\theta \coloneqq \inf\{\norm{F}_\mathcal{F} : F(\theta)=f, F \in \mathcal{F}\}$.

A Banach space $B$ has the \emph{Radon--Nikodym property} if every bounded linear operator\linebreak $T:\L^1([0,1])\to B$ can be represented by a function in $g\in \L^\infty([0,1];B)$ via $Tf=\int_{[0,1]}fg\,\mathrm{d}x$. This is Peetre's definition in~\cite{Peetre}. It can equivalently be given in terms of validity of a $B$-valued Radon--Nikodym theorem, see~\cite[\S~III,~Thm.~V]{DiestelUhl}, where it is enough to take the underlying measure space as $[0,1]$ with Lebesgue measure, see~\cite[Cor.~2.14]{Pisier}.


\section{Strategy}
\label{sec: strat}

We start from an interpolation couple for which the lower complex interpolation spaces are not Gagliardo closed. Of course, for the starting point, none of the spaces will have the Radon--Nikodym property.

In the following, all spaces of sequences are indexed over the natural numbers $\N = \{1,2,\ldots\}$.
Specifically, we consider the Banach space of null sequences $\c_0$ and weighted companions such as $\c_0(2^{-n}) \coloneqq \{x \in \C^\N : (2^{-n} x_n)_n \in \c_0 \}$, endowed with the norm $\norm{(x_n)}_{\c_0(2^{-n})}\coloneqq\norm{(2^{-n}x_n)}_\infty$. The interpolation couple that we work with is
\begin{align*}
     (B_0, B_1) \coloneqq (\c_0, \c_0(2^{-n})).
\end{align*}
Since $B_0 \subseteq B_1$, we have $B_0 \cap B_1 = B_0$ and $B_0 + B_1 = B_1$ with equivalent norms. In particular, Gagliardo closures with respect to this couple are taken in the norm of $B_1$.
The following can be found, e.g., in~\cite[\S1.18.1,~Rem.~2]{Triebel}:

\begin{lem}\label{lem: complex interpol c0}
   Let $\theta \in (0,1)$. Then $[\c_0,\c_0(2^{-n})]_\theta=\c_0(2^{-n\theta})$ with equal norms.
\end{lem}

By combining results from the literature (in particular~\cite[Thm.~1]{Lozanovskii}) it may be shown that $[B_0, B_1]_\theta$ is not Gagliardo closed and that, in fact, we have
\begin{align*}
    [\c_0,\c_0(2^{-n})]^\theta =\Gbar{[\c_0,\c_0(2^{-n})]}_\theta = \ell^\infty(2^{-n \theta}).
\end{align*} 
For the sake of this outline, however, it is much more instructive to construct one sequence demonstrating Gagliardo non-closedness explicitly. We let  $\bb\coloneqq(2^{n\theta})_n$ be the prototype of a sequence in $\ell^\infty(2^{-n \theta}) \setminus \c_0(2^{-n\theta})$ and, for $j \in \N$, consider the \enquote{finite approximants}
\begin{align*}
    \bb^j \coloneqq (2^\theta,\ldots,2^{j \theta}, 0, \ldots) \in \c_0.
\end{align*}

\begin{lem}\label{lem: bj-conv}
Let $\theta \in (0,1)$. The sequence $(\bb^j)_j$ is bounded in $[\c_0, \c_0(2^{-n})]_\theta$ and converges to $\bb$ in $\c_0(2^{-n})$. In particular, we have $\bb \in \Gbar{[\c_0,\c_0(2^{-n})]}_\theta$ but $\bb \notin [\c_0,\c_0(2^{-n})]_\theta$.
\end{lem}

\begin{proof}
    Let $j \in \N$. We have $\|\bb^j\|_{[\c_0, \c_0(2^{-n})]_\theta} = 1$ by Lemma~\ref{lem: complex interpol c0} and, moreover,
    \begin{align*}
        \|\bb - \bb^j\|_{\c_0(2^{-n})} = \sup_{n \geq j+1} |2^{-n} 2^{n\theta}| = 2^{-(j+1)(1-\theta)} \xrightarrow{j\to\infty}0. &\qedhere
    \end{align*}
\end{proof}

The upshot is that Gagliardo non-closedness follows from considerations along an increasing sequence of the finite dimensional approximations $\bb^j$, which we view as elements of $B_0 = \c_0$. What we are missing is the Radon--Nikodym property of $\c_0$. The idea is now to embed this model into a much larger ambient space by viewing each $\bb^j$ not as an element of $\c_0$ (which does not have the Radon--Nikodym property) but as an element of $\C^j$ (which does have the Radon--Nikodym property). 


\section{Proof of Theorem~\ref{thm: main}}
\label{sec: proof}

We retain notation for the model couple $(B_0, B_1)$ from the previous section. For $k\in\N$, it will be convenient to view $\C^k$ as a subspace of $\c_0$, that is, we identify
\begin{align*}
    \C^k\cong\{(x_n)\in \c_0 : x_n = 0\text{ whenever }n \geq k+1\}.
\end{align*}
In accordance with Section~\ref{sec: strat}, we introduce two spaces that can accommodate elements of $\C^k$ for arbitrarily large $k$: 
\begin{align*}
    X_0&\coloneqq \bigoplus_{k\in\N}^{\ell^1}\C_{\|\cdot\|_\infty}^k
    \coloneqq \big\{ x = (x^k)_k : x^k \in \C^k,\ (\norm{x^k}_\infty)_k \in \ell^1 \big\}, \quad \norm{x}_{X_0} \coloneqq \sum_{k\in\N} \norm{x^k}_\infty, \\
    X_1&\coloneqq\bigoplus_{k\in\N}^{\c_0}\C_{\|2^{-k}\cdot\|_\infty}^k
\coloneqq\bigl\{y=(y^k)_k:y^k\in\C^k,\ (\norm{y^k}_\infty)_k \in \c_0(2^{-k}) \bigr\}, \quad \| y\|_{X_1}\coloneqq\sup_{k\in\N} 2^{-k} \|y^k\|_\infty.
\end{align*}
The norm on $X_1$ mimicks the weighted norm on $B_1=\c_0(2^{-n})$. We also note that $X_0\subseteq X_1$ with continuous inclusion, as the respective norms in the definition of $X_0$ are stronger.

Our first observation is that the $\ell^1$-type topology on $X_0$ gives this space the Radon--Nikodym property.

\begin{lem}\label{lem: X_0-RN}
    $X_0$ has the Radon--Nikodym property.
\end{lem}
\begin{proof}
    According to~\cite[Cor.~2.15]{Pisier}, it suffices to show that $X_0$ is separable and a dual space.
    Separability follows immediately since $X_0$ is a countable $\ell^1$-sum of separable Banach spaces. Moreover, we have $X_0\cong Y'$, where 
    \begin{align*}
        Y \coloneqq \bigoplus_{k\in\N}^{\c_0}\C_{\|\cdot\|_1}^k \coloneqq \big\{ y = (y^k)_k : y^k \in \C^k,\ (\norm{y^k}_1) \in \c_0 \big\}, \quad \norm{y}_Y \coloneqq \sup_{k\in\N} \norm{y^k}_1
    \end{align*}
    and the duality map is the natural one, namely
    \begin{align*}
        \langle x, y \rangle_{X_0, Y} = \sum_{k \in \N} \langle x^k, y^k \rangle_{\C^k}.
     \end{align*}
    Indeed, this follows by repeating the short argument that for any Banach space $B$ the $B'$-valued summable sequences are in duality with the $B$-valued null sequences, see, e.g.,~\cite[Lem.~1.11.1]{Triebel}. The only modification is that for each index $k$ we do not use the fixed $B, B'$-duality but that $(\C^k, \|\cdot\|_\infty)$ is isometrically isomorphic to the dual of $(\C^k, \|\cdot\|_1)$.
\end{proof}

Now, we introduce the couple $(A_0,A_1)$ that shall satisfy the properties in Theorem~\ref{thm: main} by enhancing $(X_0, X_1)$ by one further component that can accommodate an infinite sequence. The following linear operator plays an important role in doing so without losing the Radon--Nikodym property of $X_0$ (as will be seen in Lemma~\ref{lem: A_0-RN} below).

\begin{lem}\label{lem: Sigma}
    The following linear operator is a contraction:
    \begin{align*}
        \Sigma:X_0\to B_0,\quad(y^k)_k\mapsto\sum_{k=1}^\infty y^k.
    \end{align*}
\end{lem}

\begin{proof}
    Simply note that given $y \in X_0$ the series defining $\Sigma y$ converges absolutely in $B_0 = \c_0$ by definition of the norm on $X_0$.
\end{proof}

With this at hand we introduce
\begin{align*}
\begin{split}
    A_0&\coloneqq \big \{(x,b) \in  X_0\oplus B_0 : b = \Sigma x \big \}, \quad \|(x,b)\|_{A_0} \coloneqq \max \big \{ \|x\|_{X_0}, \|b\|_{B_0} \big\},\\
    A_1&\coloneqq X_1\oplus B_1, \quad \|(y,b)\|_{A_1} \coloneqq \max \big\{ \|y\|_{X_1}, \|b\|_{B_1} \big\} ,
\end{split}
\end{align*}
We note that we have again $A_0\subseteq A_1$, so that Gagliardo closures are taken with respect to the norm on $A_1$. Next, we formalize how the objects from Section~\ref{sec: strat} are found within $A_0$ and $A_1$. Let $j \in \N$. Given a (scalar) sequence $b=(b_n)_n$, we write
\begin{align*}
\ceil{b}^j\coloneqq(b_1,\ldots,b_j,0,\ldots)\in \C^j
\end{align*}
for the starting block of length $j$. For any $y \in\C^j$ we write
\begin{align*}
\be^jy\coloneqq(\zero,\ldots,\zero,y,\zero,\ldots)\in X_0,
\end{align*}
where we insert $y$ at the $j$-th position. This furnishes natural linear contractions between the model $(B_0, B_1)$ and $(A_0,A_1)$.

\begin{lem}\label{lem: Timo waere stolz auf mich}
Let $\pi : A_1 \to B_1$ be the projection on the second coordinate and for $j \in \N$ let $T_j: B_1\to A_1$ be defined by $Tb \coloneqq (\be^j\ceil{b}^j,\ceil{b}^j)_j$. Then each horizontal arrow in the following diagram is a linear contraction:
\begin{center}
    \begin{tikzcd}[row sep=1cm, column sep=3cm]
        A_0 \arrow[r,shift left,"\pi"] \arrow[d,hook] & B_0 \arrow[l,shift left,"T_j"] \arrow[d,hook]\\
        A_1 \arrow[r,shift left,"\pi"] & B_1 \arrow[l,shift left,"T_j"]
    \end{tikzcd}
\end{center}
\end{lem}

\begin{proof}
Contractivity of $\pi$ on $A_0$ and $A_1$ follows by definiton of the norms. As for $T_j$, we take any $b=(b_n)_n\in B_1$ and compute
\begin{align*}
    \| T_jb\|_{A_1}
    =\max \big\{2^{-j}\|\ceil{b}^j\|_\infty,\|\ceil{(2^{-n}b_n)}^j\|_\infty \big\}
    \leq\|(2^{-n}b_n)\|_\infty
    =\| b\|_{B_1}.
\end{align*}
Next, we note that $T_jb\in A_0$ in view of $\Sigma(\be^j\ceil{b}^j)=\ceil{b}^j$. Thus, using Lemma~\ref{lem: Sigma}, we get
\begin{align*} 
    \| T_jb\|_{A_0} =\|\ceil{b}^j\|_\infty \leq\| b\|_{B_0}. & \qedhere
\end{align*}
\end{proof}

Within the above formalism we find the approximation sequences for $\bb$ as $\bb^j=\ceil{\bb}^j$. As their realizations within $(A_0,A_1)$ we take
\begin{align*}
    \ba^j \coloneqq T_j \bb^j = (\be^j\bb^j,\bb^j)\in A_1, \qquad \ba\coloneqq(\zero,\bb) \in A_1.
\end{align*}

The next lemma is the exact analog of Lemma~\ref{lem: bj-conv}.

\begin{lem}\label{lem: aj-conv}
Let $\theta \in (0,1)$. The sequence $(\ba^j)_j$ is bounded in $[A_0, A_1]_\theta$ and converges to $\ba$ in $A_1$. In particular, we have $\ba \in \Gbar{[A_0, A_1]}_\theta$ but $\ba \notin [A_0, A_1]_\theta$.
\end{lem}

\begin{proof}
    As we know that $\bb^j\to\bb$ in $B_1$ by Lemma~\ref{lem: bj-conv}, the proposed convergence of $(\ba^j)$ follows once we show that $\be^j\bb^j\to\zero$ in $X_1$. This, however, is straightforward from 
    \begin{align*}
        \norm{\be^j\bb^j}_{X_1}
    =2^{-j} \max_{1 \leq n \leq j} \abs{2^{n\theta}}
    \leq2^{j(\theta-1)} \xrightarrow{j\to\infty}0.
    \end{align*}
    We move to the asserted boundedness. Since the lower complex method is exact (see~\cite[\S1.9.3]{Triebel}), Lemma~\ref{lem: Timo waere stolz auf mich} implies that each $T_j$ restricts to a contraction from $[B_0,B_1]_\theta$ to $[A_0,A_1]_\theta$, so that the claim follows from Lemma~\ref{lem: bj-conv}.

    So far, we know that $\ba \in \Gbar{[A_0, A_1]}_\theta$. Finally, we conclude from Lemma~\ref{lem: Timo waere stolz auf mich} by interpolation that $\pi$ maps $[A_0,A_1]_\theta$ into $[B_0,B_1]_\theta$. Since $\pi \ba = \bb$ is not contained in $[B_0,B_1]_\theta$ by Lemma~\ref{lem: bj-conv}, we therefore cannot have $\ba \in [A_0, A_1]_\theta$.
\end{proof}

What remains is to show the required structural properties of our couple $(A_0,A_1)$. This is the content of our final lemma.

\begin{lem}\label{lem: A_0-RN}
    $(A_0,A_1)$ is regular. Moreover, the projection onto the first component restricts to an isomorphism $A_0 \to X_0$, so that $A_0$ has the Radon--Nikodym property.
\end{lem}

\begin{proof}
    We start with the second part. The projection on the first component is bijective since $A_0$ is a graph and we have $\|(x,b)\|_{A_0} = \|x\|_{X_0}$ by Lemma~\ref{lem: Sigma}.
    
    We now show regularity. Let $(y,b) = ((y^k)_k, (b_n)_n) \in A_1$. 
    Since finite sequences are dense in $\c_0$-spaces it is enough to approximate $(y,b)$ by elements in $A_0$ in the case that all $y^k$ and all $b_n$ vanish for $k,n$ large enough, say for $k,n>m$. With this assumption, we have $y \in X_0$. Hence, we can write
    \begin{align}\label{eq: y-b}
        (y,b) = (y, \Sigma y) + (0 , b- \Sigma y) \eqqcolon (y, \Sigma y) + (0,c),
    \end{align}
    where the first term on the right-hand side belongs to $A_0$, and $c\in\C^m$. Next, we note that $(\be^j c)_{j\geq m}$ converges to $\zero$ in $X_1$ in the limit as $j \to \infty$ since $\norm{\be^j c}_{X_1} = 2^{-j} \norm{c}_\infty$. Hence, $(\be^j c , c)_{j \geq m}$ tends to $(0,c)$ in $A_1$, and this is a sequence in $A_0$ in view of $\Sigma(\be^j c) = c$. In total,~\eqref{eq: y-b} shows that $(y,b)$ is in the closure of $A_0$ within $A_1$.
\end{proof}

Combining the assertions of Lemma~\ref{lem: aj-conv} and Lemma~\ref{lem: A_0-RN} yields the claim of Theorem~\ref{thm: main}, the proof of which is therefore complete.


\bibliographystyle{abbrv}
\bibliography{references.bib}

\end{document}